\documentclass[11pt]{article}

\usepackage{fullpage}
\usepackage{amsfonts}
\usepackage{enumitem}
\usepackage{amsmath}
\usepackage{array}
\usepackage{amssymb}
\usepackage{amsthm}
\usepackage{hyperref}
\usepackage{mathrsfs}
\usepackage{cite}
\usepackage{aliascnt}
\usepackage{centernot}
\usepackage{dsfont}
\usepackage{stmaryrd}
\usepackage{tikz-cd}
\usepackage{longtable}
\usepackage{rotating}
\DeclareMathOperator{\Irr}{Irr}

\DeclareMathOperator{\Aut}{Aut}

\DeclareMathOperator{\lcm}{lcm}

\DeclareMathOperator{\Hom}{Hom}
\DeclareMathOperator{\cl}{cl}

\DeclareMathOperator{\Tr}{Tr}
\DeclareMathOperator{\rad}{rad}
\DeclareSymbolFont{yhlargesymbols}{OMX}{yhex}{m}{n}

\makeatletter
\newcommand*{\yhwidehat}[1]{%
  \mathaccent"7\hexnumber@\symyhlargesymbols 62 {#1}%
}
\makeatother

\begin{document}
\setlength{\parindent}{15pt}

\newtheorem{thm}{Theorem}[section]
\newcommand{\thmautorefname}{Theorem}

\newtheorem*{thm*}{Theorem}

\newaliascnt{prop}{thm}
\newtheorem{prop}[prop]{Proposition}
\aliascntresetthe{prop}
\newcommand{\propautorefname}{Proposition}

\newaliascnt{lem}{thm}
\newtheorem{lem}[lem]{Lemma}
\aliascntresetthe{lem}
\newcommand{\lemautorefname}{Lemma}

\newaliascnt{crl}{thm}
\newtheorem{crl}[crl]{Corollary}
\aliascntresetthe{crl}
\newcommand{\crlautorefname}{Corollary}

\newtheorem{thmintro}{Theorem}
\renewcommand\thethmintro{\Alph{thmintro}}
\newcommand{\thmintroautorefname}{Theorem}

\newaliascnt{qstintro}{thmintro}
\newtheorem{qstintro}[qstintro]{Question}
\renewcommand\theqstintro{\Alph{qstintro}}
\aliascntresetthe{qstintro}
\newcommand{\qstintroautorefname}{Question}

\newaliascnt{conj}{thm}
\newtheorem{conj}[conj]{Conjecture}
\aliascntresetthe{conj}
\newcommand{\conjautorefname}{Conjecture}

\theoremstyle{definition}
\newaliascnt{dfn}{thm}
\newtheorem{dfn}[dfn]{Definition}
\aliascntresetthe{dfn}
\newcommand{\dfnautorefname}{Definition}
\newaliascnt{rmk}{thm}
\newtheorem{rmk}[rmk]{Remark}
\aliascntresetthe{rmk}
\newcommand{\rmkautorefname}{Remark}

\newaliascnt{exm}{thm}
\newtheorem{exm}[exm]{Example}
\aliascntresetthe{exm}
\newcommand{\exmautorefname}{Example}

\newaliascnt{qst}{thm}
\newtheorem{qst}[qst]{Question}
\aliascntresetthe{qst}
\newcommand{\qstautorefname}{Question}

\newtheorem*{qst*}{Question}

\numberwithin{equation}{section}

\title{Wilde's conjecture and applications}
\author{Lee Tae Young\\\small Department of Mathematics and Statistics, Binghamton University, Binghamton, NY 13902, USA\\ \small tae.young@binghamton.edu\\ \small ORCID: 0000-0002-6849-3599}

\maketitle

\begin{abstract}
We prove Wilde's conjecture on zeros of characters, order of elements and character ratios of finite groups. The proof is elementary and does not depend on the classification of finite simple groups. We also present several consequences of the conjecture, including several results related to open conjectures in character theory, an improvement of divisibility problem of number of solutions of equations in finite groups. We also give a solution of an open question concerning Hurwitz numbers, and give an extension using Wilde's conjecture.
\end{abstract}



\tableofcontents

\section{Introduction}

Since Burnside proved the existence of zeros of every nonlinear irreducible character, various aspects of zeros of characters have been studied. Arguably, the most notable result on the zeros is the famous result by Brauer and Nesbitt, which says that $p$-defect zero characters vanish at every $p$-singular element. As a consequence of Brauer's second main theorem, this result can be extended to general characters and elements whose $p$-part is not conjugate to an element of a defect group of the $p$-block containing the character. However, many fundamental questions still remain poorly understood. One such question is Wilde's conjecture, which can be viewed as an extension of the Brauer-Nesbitt result.

\begin{conj}[{\upshape \cite{Wilde}}]\label{WildeConj}
Let $G$ be a finite group, $\chi\in\Irr(G)$ and $g\in G$. Then either $o(g)\chi(1)$ divides $|G|$ or $\chi(g)=0$. Equivalently, for each prime $p$, either $o(g_p)\chi(1)_p$ divides $|G|_p$ or $\chi(g)=0$. 
\end{conj}

Wilde proved the conjecture for soluble groups in his original paper, as well as several general results including $o(g)\rad(o(g))\chi(1)^2\mid |G|^2$ whenever $\chi(g)\neq 0$, where $\rad(o(g))$ denotes the product of all prime divisors of $o(g)$. Recently, Malle, Navarro and Tiep \cite{MNT} reduced the conjecture to a stronger statement on nearly simple groups, and proved several special cases. 

In this paper, we prove Wilde's conjecture without reducing to almost simple groups. 
\begin{thm}
Wilde's conjecture holds for every finite group.
\end{thm}
The proof does not use the classification of finite simple groups; instead, it extends general and elementary arguments in Wilde's original paper. 

We also give several immediate applications of Wilde's conjecture. In Section 4, we list consequences of Wilde's conjecture related to several open questions in character theory, namely a conjecture of Rossi and Sambale \cite{RS}, Harada's conjecture II \cite{Harada} and a conjecture of Navarro and Tiep \cite{NT}. Section 5 concerns applications of Wilde's conjecture combined with counting formulas of Frobenius to study divisibility problems of number of solutions of equations, including an improvement of L. Solomon's result \cite{Solomon} and subsequent works \cite{Isaacs-Systems, KM, BKV}. It is well known that Frobenius' formula and its variations can be used to compute Hurwitz numbers, and we resolve an open question \cite{Bryan, BP} about these numbers in Section 6.

\section{An equivalent formulation using class sums}

Let $G$ be a finite group, and $\Irr(G)$ be the set of complex irreducible characters of $G$. For $\chi\in\Irr(G)$ and $g\in G$, let $\omega_\chi(g^G)=\frac{|g^G|\chi(g)}{\chi(1)} $ be the central character value at the class $g^G$; as usual, we extend this to an algebra homomorphism $\mathbf{Z}(\mathbb{C}G)\rightarrow \mathbb{C}$. We denote by $o(g)$ the order of the element $g\in G$. For each prime $p$ and for each $n\in \mathbb{Z}_{>0}$, we denote by $n_p$ and $n_{p'}$ the $p$-part and $p'$-part of $n$, that is, $n_p$ is the highest power of $p$ dividing $n$ and $n_{p'} = n / n_p$. For a group element $g\in G$, the $p$-part $g_p$ and $p'$-part $g_{p'}$ are elements of $G$ which commute with each other such that $o(g)_p=o(g_p)$, $o(g)_{p'}=o(g_{p'})$, and $g_pg_{p'}=g$; it is an elementary fact that $g_p$ and $g_{p'}$ are uniquely determined elements of $\langle g\rangle$. We use the symbol $\sim_G$ to mean ``conjugate in $G$''.

Throughout this and the following section, we fix a finite group $G$, a prime $p$, a complex irreducible character $\chi\in\Irr(G)$, and a primitive $\exp(G)$th root of unity $\zeta\in \mathbb{C}$. Let $E=\mathbb{Q}(\zeta)$, and let $\mathcal{O}=\mathbb{Z}_{(p)}[\zeta]$, which is the ring of integers of $E$ localized at $\mathbb{Z}\setminus p\mathbb{Z}$, so that every integer prime to $p$ is invertible in $\mathcal{O}$.

Let us denote by $K_g$ the class sum $\sum_{h\in g^G}h\in \mathbf{Z}(\mathbb{C}G)$. We consider the product of a class and its inverse: $K_zK_{z^{-1}}$. Fix $\chi\in\Irr(G)$. Since the central character $\omega_\chi$ is an algebra homomorphism from $\mathbf{Z}(\mathbb{C}G)$ to $\mathbb{C}$, we have \begin{align}\omega_\chi(K_zK_{z^{-1}}) &= \omega_\chi(K_z)\omega_\chi(K_{z^{-1}}) = \frac{|z^G|^2\chi(z)\chi(z^{-1})}{\chi(1)^2} = \frac{|z^G|^2|\chi(z)|^2}{\chi(1)^2}\nonumber\\&= \omega_\chi\left(\sum_{\substack{x\in z^G\\y\in (z^{-1})^G}}xy\right) = \frac{1}{\chi(1)}\sum_{\substack{x\in z^G\\y\in (z^{-1})^G}}\chi(xy) .\label{omega_sum}
\end{align}

Following the main ideas of Wilde's original paper \cite{Wilde}, we find an equivalent formulation of \autoref{WildeConj}. In \cite[Section 5]{Wilde}, he studies the group $$\Aut_{G,p}^0(g) =\begin{cases} \{ m\in \mathbb{Z}/o(g)\mathbb{Z} : g^m\in g^G, m\equiv 1\text{ mod }4o(g)_{2'} \}& \text{ if }p=2 \text{ and }4\mid o(g)\\\{ m\in \mathbb{Z}/o(g)\mathbb{Z} : g^m\in g^G, m\equiv 1\text{ mod }po(g)_{p'} \}& \text{ otherwise}\end{cases}$$ for $g\in G$. Instead of this, we will use an actual subgroup of $G$.
\begin{dfn}
For each prime $p$ and each element $g\in G$, let $R_{g,p}$ be the largest subgroup of $\langle g_p\rangle$ such that $gR_{g,p}\subseteq g^G$. 
\end{dfn}
This is closely related to $\Aut_{G,p}^0(g)$: we have $$R_{g,p}  = \{ g^{-1}g^m : m\in \Aut_{G,p}^0(g)   \}   $$ except when $p=2$, $o(g_2)\geq 4$ and all generators of $\langle g_2\rangle$ are in $g^Gg_{2'}^{-1}$, in which case we have $$R_{g,2} = \langle g_2^2 \rangle>\langle g_2^4\rangle=\{g^{-1}g^m:m\in \Aut_{G,2}^0(g)\}.$$ In particular, $|\Aut_{G,p}^0(g)|$ divides $|R_{g,p}|$. 

Using $R_{g,p}$, we get the following formulation of the conjecture (compare with \cite[Lemma 2.5, Theorem 2.6]{Wilde}).

\begin{thm}\label{conj_classsum}
Let $z\in G$. Suppose that $o(z_p)\chi(1)_p\nmid |G|_p$. Then  \begin{equation}\omega_\chi(K_zK_{z^{-1}})\in \frac{p|R_{z,p}||G|_p }{\chi(1)_p|\mathbf{C}_G(z)|_p}\mathcal{O}.
\end{equation}
\end{thm}

This theorem will be proved in the next section. 

\begin{prop}\label{equivalence_proof}
\autoref{WildeConj} for the prime $p$ and \autoref{conj_classsum} are equivalent.
\end{prop}

\begin{proof}
If \autoref{WildeConj} is true for $p$, then for $z$ in \autoref{conj_classsum}, $\chi(z)=\chi(z^{-1}) = 0$, so $\omega_\chi(K_zK_{z^{-1}})=\omega_\chi(K_z)\omega_\chi(K_{z^{-1}})=0$.

Conversely, suppose that \autoref{conj_classsum} holds. Let $g\in G$ be any element such that $o(g_p)\chi(1)_p$ does not divide $|G|_p$. We prove that $\chi(g)=0$. To prove this, following Wilde \cite[Section 2]{Wilde}, we consider the \emph{rational $p$-section} $$T_p(g) = \{z\in G: \langle z_p\rangle \sim_G \langle g_p\rangle\},$$ and the class function $$\theta_g = \chi\overline{\chi}\delta_{T_p(g)}\text{ where }\delta\text{ is the indicator function } \delta_{T_p(g)}(x) = \begin{cases}1&\text{if }x\in T_p(g)\\0&\text{otherwise}\end{cases} $$ to show that the inner product $[\theta_g,1_G]= \frac{1}{|G|}\sum_{z\in T_p(g)}|\chi(z)|^2 = 0$; since $g\in T_p(g)$, this would imply $\chi(g)=0$. 

Note that since $1\notin T_p(g)$, $$0\leq [\theta_g,1_G] = \frac{1}{|G|}\sum_{z\in T_p(g)}|\chi(z)|^2 < \frac{1}{|G|}\sum_{z\in G}|\chi(z)|^2 = [\chi,\chi]=1.$$ Also, by \cite[Lemma 2.3]{Wilde}, $|\mathbf{C}_G(g_p)|_p\delta_{T_p(g)}$ is a virtual character of $G$, so that $[\theta_g,1_G] = [\chi\overline{\chi},\delta_{T_p(g)}]\in \frac{1}{|\mathbf{C}_G(g_p)|_p}\mathbb{Z}.$ Therefore, it suffices to show that $[\theta_g,1_G]\in \mathcal{O}$, since $\mathcal{O}\cap \frac{1}{|\mathbf{C}_G(g_p)|_p}\mathbb{Z} = \mathbb{Z}$.

First, we collect the Galois conjugates over a suitable field. Consider the partition of $T_p(g)$ into orbits under the (free) action of $$D=\{1 + p^2j\in \mathbb{Z}/o(g_p)\mathbb{Z}: j\in \mathbb{Z}\}\leq (\mathbb{Z}/o(g_p)\mathbb{Z})^\times$$ on $T_p(g)$ given as $u\cdot z = z_p^uz_{p'}$ for $u\in D$ and $z\in T_p(g)$. The choice of $D$ will be explained at the end of the proof; for now, note that this partition is finer than the partition used in the proof of \cite[Lemma 2.5]{Wilde}. The sum of the terms of $[\theta_g,1_G]$ over the orbit containing an element $z\in T_p(g)$ is $$\frac{1}{|G|}\sum_{u\in D}|\chi(z_p^u z_{p'})|^2 = \frac{1}{|G|}\Tr_{L_z/F_z}\left(|\chi(z)|^2\right) $$ where $L_z=\mathbb{Q}(\xi)$ for some primitive $o(z)$th root of unity, $F_z = L_z^{D}$ is the fixed field of $D$ acting on $L_z$ by raising $\xi^{o(z)_{p'}}$ to powers while fixing $\xi^{o(z)_p}$, and $\Tr_{L_z/F_z}$ is the field trace. Note that $L_z$ and $F_z$ depend only on the orbit. 

$G$ acts by conjugation on the set of $D$-orbits of $T_p(g)$. The number of $G$-conjugates of a $D$-orbit containing $z$ is $|z^G|/| z^G\cap z^D|$. Since the above sum is invariant under conjugation by elements of $G$, if $Y$ is a set of representatives of orbits of the action of $D\times G$ on $T_p(g)$, then \begin{align*}
&[\theta_g, 1_G] = \frac{1}{|G|} \sum_{z\in T_p(g)}|\chi(z)|^2 =  \frac{1}{|G|}\sum_{z \in Y}\frac{|z^G|}{|z^G\cap z^D|} \Tr_{L_z/F_z}\left(|\chi(z)|^2\right) =\sum_{z \in Y}\frac{\Tr_{L_z/F_z}\left(|\chi(z)|^2\right)}{|\mathbf{C}_G(z)||z^G\cap z^D|} .
\end{align*}

By the assumption that \autoref{conj_classsum} holds and \eqref{omega_sum}, we know that $$|\chi(z)|^2 \in  \frac{p|R_{z,p}|\chi(1)_p}{|z^G|_p} \mathcal{O}.$$ By \cite[Lemma 5.5]{Wilde} we get $\Tr_{L_z/F_z}\left(\frac{|z^G|_p}{p|R_{z,p}|\chi(1)_p}|\chi(z)|^2\right)\in [L_z:F_z]\mathcal{O} = |D|\mathcal{O}$. Therefore the summand of $[\theta_g,1_G]$ for each $z\in Y$ as given above satisfies $$\frac{\Tr_{L_z/F_z}\left(|\chi(z)|^2\right)}{|\mathbf{C}_G(z)||z^G\cap z^D|} \in  \frac{p|D||R_{z,p}|\chi(1)_p}{|z^G|_p|\mathbf{C}_G(z)|_p|z^G\cap z^D|_p}  \mathcal{O}.$$ Note that $o(g_p)\mid p^{2}|D|$; combining this with the assumption $o(g_p)\chi(1)_p\nmid |G|_p$, we see that $p|D|\chi(1)_p$ is divisible by $|G|_p=|z^G|_p|\mathbf{C}_G(z)|_p$. Also, $$|z^G\cap z^D| = |\{1+p^2j\in \mathbb{Z}/o(z_p)\mathbb{Z}: z_p^{1+p^2j}z_{p'}\in z^G \}|=|\{ m\in (1 + p^2o(z)_{p'}\mathbb{Z})/o(z)\mathbb{Z}:  z^m\in z^G  \}|$$ where the second equality follows from the Chinese remainder theorem together with the fact $z_{p'}^m=z_{p'}$ for $m\in (1+p^2o(z)_{p'}\mathbb{Z})/o(z)\mathbb{Z}$. Note that the set on the right-hand side is a subgroup of $\Aut_{G,p}^0(z)$; this is the reason for the choice of $D$ we promised to explain earlier. In particular, $|z^G\cap z^D|$ divides $|\Aut_{G,p}^0(z)|$, which in turn divides $|R_{z,p}|$ as we saw above. Therefore $[\theta_g, 1_G]\in \mathcal{O}$.
\end{proof}

\section{A partition of $z^G\times (z^{-1})^G$ and the proof of \autoref{conj_classsum}}
Fix $z\in G$ as in \autoref{conj_classsum}. To prove \autoref{conj_classsum}, we take a suitable partition of $z^G\times (z^{-1})^G$, and prove the required divisibility for the sum \eqref{omega_sum} over each part. We construct such a partition based on the following lemma of Isaacs and Navarro (which they describe as a ``presumably well known'' fact):
\begin{lem}{{\upshape\cite[Lemma 7.1]{IN}}}\label{IsaacsNavarroLemma}
Let $H$ be a subgroup of a finite group $G$ and let $\chi\in\Irr(G)$. Then for all $z\in G$, the algebraic integer $\chi(\widehat{HzH})$ is divisible by $|H|$, where $\widehat{HzH}$ denotes the element sum in $\mathbb{C}G$ of $(H,H)$-double coset $HzH$ containing $z$ (as opposed to $\left(\sum_{h\in H}h\right)z\left(\sum_{h\in H}h\right)$).
\end{lem}

To use this lemma, we build a partition such that if $S$ is one part of the partition, then $\{xy : (x,y)\in S\}$ is an $(H, H)$-double coset for some $p$-subgroup $H$, and every element of this double coset is realized by the same number of pairs $(x,y)$. It is tempting to work with sets of the form $Hx\times yH$, but since different pairs in $z^G\times (z^{-1})^G$ might need separate treatment, we need a more flexible construction. We use a partition whose parts are of the following form: $$S=aU\times bV\text{ for some }a,b\in G\text{ and }U,V\leq G\text{, where }H=U^bV\text{ is a subgroup and }ab\in \mathbf{N}_G(H).$$ Under these assumptions, we have $$\sum_{(x,y)\in S}\chi(xy) = \sum_{u\in U, v\in V}\chi(aubv) = \sum_{u\in U, v\in V}\chi(abu^bv) = \frac{|U^b||V|}{|H|} \chi(\widehat{abH})=\frac{|U||V|}{|H|} \chi(\widehat{HabH}).$$ Therefore, \autoref{IsaacsNavarroLemma} shows that $\sum_{(x,y)\in S}\chi(xy)$ is divisible by $|S|=|U||V|$. 

For an additional $p$-power factor, we may merge them into a larger part, and the number of parts we merged would give an additional $p$-power factor. The easiest way to do this is making the partition to have many parts conjugate under $G$: $aU\times bV$ and $(aU)^g\times (bV)^g$ for $g\in G$ would have the same sum. Therefore, we want our partition to be stable under conjugation by $G$, so that the parts are permuted by conjugation by $G$, where the orbits have lengths divisible by sufficiently large power of $p$. 

In the statement of \autoref{conj_classsum}, we claimed that $\frac{|R_{z,p}|}{|\mathbf{C}_G(z)|_p}\frac{p|G|_p}{\chi(1)_p}$ divides $\omega_\chi(K_zK_{z^{-1}})$. Therefore, it is natural to use $xR_{x,p}\subseteq x^G=z^G$ for each $x\in z^G$ to construct the partition. They already satisfy one of the properties we want, namely the conjugates being pairwise disjoint. However, for each $(x,y)\in z^G\times (z^{-1})^G$, it is not necessarily true that $(R_{x,p})^yR_{y,p}$ is a subgroup and $xy\in \mathbf{N}_G((R_{x,p})^yR_{y,p})$. We need to use smaller parts to achieve these properties.

Suppose that $U\leq R_{x,p}$ and $V\leq R_{y,p}$ satisfy these properties, and let $H=U^yV\leq G$. Note that $x\in \mathbf{C}_G(R_{x,p})\leq \mathbf{C}_G(U)$, and similarly $y\in\mathbf{C}_G(V)$. As a consequence of these properties, we must have \begin{equation}\label{h=uv}H=UV\unlhd \langle x,y\rangle.\end{equation} Indeed, we have $$U = U^{x^{-1}} = U^{yy^{-1}x^{-1}} =  (U^y)^{(xy)^{-1}}\leq (U^yV)^{(xy)^{-1}} = H^{(xy)^{-1}} = H\text{ so that }UV\subseteq  H.$$ Since $|UV| = \frac{|U||V|}{|U\cap V|} = \frac{|U^y||V|}{|U^y\cap V|} = |H|$, we get $UV=H$. Also, $$H^y = U^yV^y = U^yV = H\text{, so }y\in \mathbf{N}_G(H)\text{ and }x = xyy^{-1}\in \mathbf{N}_G(H).$$ So we get \eqref{h=uv}. 

Since we want the number of conjugates to be divisible by $\frac{p|R_{z,p}||G|_p}{|\mathbf{C}_G(z)|_p|U|_p|V|_p}$, we want the stabilizer $\mathbf{N}_G(xU\times yV)$ to have $|\mathbf{N}_G(xU\times yV)|_p \leq \frac{|\mathbf{C}_G(z)|_p|U|_p|V|_p}{p|R_{z,p}|}$. By the orbit-stabilizer theorem applied to conjugation action of $\mathbf{N}_G(xU\times yV)$ on $x$, we have \begin{align*}
|\mathbf{N}_G(xU\times yV)|_p &= |x^{\mathbf{N}_G(xU\times yV)}|_p|\mathbf{C}_{\mathbf{N}_G(xU\times yV)}(x)|_p.
\end{align*} 
Note that since $\mathbf{N}_G(xU\times yV)\leq \mathbf{N}_G(xU)$, we have $x^{\mathbf{N}_G(xU\times yV)}\subseteq  xU$, so the first factor divides $|U|_p$. The second factor must be turned into an expression involving $|\mathbf{C}_G(z)|_p=|\mathbf{C}_G(x)|_p$ and $|R_{z,p}|=|R_{x,p}|$; indeed, since $\mathbf{C}_G(x) \geq \langle x_p\rangle\mathbf{C}_{\mathbf{N}_G(xU\times yV)}(x)$, we have $$|\mathbf{C}_G(x)|_p \geq |\langle x_p\rangle\mathbf{C}_{\mathbf{N}_G(xU\times yV)}(x)|_p = \frac{|\langle x_p\rangle||\mathbf{C}_{\mathbf{N}_G(xU\times yV)}(x)|_p}{|\langle x_p\rangle \cap \mathbf{C}_{\mathbf{N}_G(xU\times yV)}(x)|_p} = \frac{|\langle x_p\rangle||\mathbf{C}_{\mathbf{N}_G(xU\times yV)}(x)|_p}{|\langle x_p\rangle \cap \mathbf{N}_G(xU\times yV)|_p}  $$ so that $$|\mathbf{N}_G(xU\times yV)|_p = |x^{\mathbf{N}_G(xU\times yV)}|_p|\mathbf{C}_{\mathbf{N}_G(xU\times yV)}(x)|_p \leq \frac{|U|_p|\mathbf{C}_G(z)|_p}{|\langle x_p\rangle : \langle x_p\rangle \cap \mathbf{N}_G(xU\times yV)|_p}.$$ 

We still need to replace the denominator on the right-hand side with something similar to $p|R_{x,p}|/|V|_p$. In fact, it suffices to use $|U|_p$ instead of $|V|_p$ if we use a construction sufficiently symmetric, since that would show that $|\mathbf{N}_G(xU\times yV)|_p$ is bounded above by both $\frac{|\mathbf{C}_G(z)|_p|U|_p^2}{p|R_{z,p}|}$ and $\frac{|\mathbf{C}_G(z)|_p|V|_p^2}{p|R_{z,p}|}$, hence by $\frac{|\mathbf{C}_G(z)|_p|U|_p|V|_p}{p|R_{z,p}|}$. Therefore, we require \begin{equation}\label{UcontainsRcapNG}U\geq R_{x,p}\cap \mathbf{N}_G(xU\times yV),\ V\geq R_{y,p}\cap \mathbf{N}_G(xU\times yV)\end{equation} which implies $$|\langle x_p\rangle : \langle x_p\rangle \cap \mathbf{N}_G(xU\times yV)|\geq |R_{x,p}:R_{x,p}\cap \mathbf{N}_G(xU\times yV)|\geq |R_{x,p}:U|$$ and the analogous inequality for $y_p$, $R_{y,p}$ and $V$. If any of the inequalities is strict, then we also get the remaining factor $p$; if equality holds in all of them, we will need an additional argument.

Since we want the inequality to be strict in many cases, it is natural to try making $U$ and $V$ as large as possible. In fact, there is a unique largest choice of $U$ and $V$ subject to the conditions we found.
\begin{prop}\label{max_existence}
Let $(x,y)\in z^G\times (z^{-1})^G$. There is a unique largest pair of subgroups $U\leq R_{x,p}$ and $V\leq R_{y,p}$ such that $UV\unlhd \langle x,y\rangle$, and these largest $U$ and $V$ satisfy \eqref{UcontainsRcapNG}.
\end{prop}

\begin{proof}
Suppose that $U_1, U_2\leq R_{x,p}$ and $V_1,V_2\leq R_{y,p}$ satisfy $U_1V_1\unlhd \langle x,y\rangle$ and $U_2V_2\unlhd \langle x,y\rangle$. Since $R_{x,p}$ and $R_{y,p}$ are subgroups of the cyclic $p$-groups $\langle x_p\rangle$ and $\langle y_p\rangle$, we have either $U_1\leq U_2$ or $U_2\leq U_1$, and either $V_1\leq V_2$ or $V_2\leq V_1$. If $U_1>U_2$ and $V_1<V_2$, then we get $$U_1V_2 = (U_1V_1)V_2 = (V_1U_1)V_2 = V_1(U_1U_2)V_2 =(U_1V_1)(U_2V_2)\unlhd \langle x,y\rangle.$$ Hence the pair $U_1, V_2$ satisfies the condition and is larger than both pairs $U_1, V_1$ and $U_2, V_2$. Therefore there exists a unique largest choice of $U, V$ satisfying $UV\unlhd \langle x,y\rangle$.

Suppose that $U,V$ are the largest such subgroups. Let $\tilde{U}=R_{x,p}\cap \mathbf{N}_G(xU\times yV)$ and suppose that $U\not\geq \tilde{U}$ so that \eqref{UcontainsRcapNG} fails. Since both are subgroups of the cyclic $p$-group $R_{x,p}$, the reverse inclusion holds: $U\leq \tilde{U}$. Then $\tilde{U}V = \tilde{U}(UV)$ is a subgroup of $\langle x,y\rangle$ since $UV\unlhd \langle x,y\rangle$. Moreover, we get $(\tilde{U}V)^x = (\tilde{U}UV)^x = \tilde{U}(UV)^x = \tilde{U}UV=\tilde{U}V$. Also, if $\tilde{x}\in \tilde{U}$, then $\tilde{x}$ normalizes $yV$, so $$\tilde{x}^y = y^{-1}\tilde{x}y\tilde{x}^{-1}\tilde{x} \in  y^{-1}yV\tilde{x}=V\tilde{x}.$$ Hence $(\tilde{U}V)^y = \tilde{U}^yV^y \subseteq V\tilde{U}V = \tilde{U}V$. Therefore $\tilde{U}V\unlhd \langle x,y\rangle$. By the maximality of the pair $U,V$, this is impossible, so $U\geq \tilde{U}$, and similarly $V\geq R_{y,p}\cap \mathbf{N}_G(xU\times yV)$, so \eqref{UcontainsRcapNG} holds for $U$ and $V$.
\end{proof}

We now prove \autoref{conj_classsum} using this partition.

\begin{proof}[Proof of \autoref{conj_classsum}]
For each $(x,y)\in z^G\times (z^{-1})^G$, let $U_{x,y}$ and $V_{x,y}$ be the largest $U$ and $V$ as in \autoref{max_existence}. 

(1) The sets $xU_{x,y}\times yV_{x,y}$ form a partition of $z^G\times (z^{-1})^G$, and $G$ permutes them by conjugation. \\Clearly, $(x,y)\in xU_{x,y}\times yV_{x,y}$, so the union of these sets covers $z^G\times (z^{-1})^G$. For the disjointness, let $(\tilde{x},\tilde{y})\in xU_{x,y}\times yV_{x,y}$. Then $\tilde{x}\in xU_{x,y} \subseteq  xR_{x,p}  \subseteq x\langle x_p\rangle\cap x^G$, so $\langle \tilde{x}_p\rangle = \langle x_p\rangle$ and $x_{p'}=\tilde{x}_{p'}$. Hence $\tilde{x}R_{x,p} \subseteq xR_{x,p}R_{x,p}=xR_{x,p}\subseteq x^G=\tilde{x}^G$, so we get $R_{x,p}=R_{\tilde{x},p}$. Similarly $\langle y_p\rangle=\langle\tilde{y}_p\rangle$, $y_{p'}=\tilde{y}_{p'}$, and $R_{y,p} = R_{\tilde{y},p}$. Now $U_{x,y}\leq R_{\tilde{x},p}$, $V_{x,y}\leq R_{\tilde{y},p}$, and $\langle x,y\rangle = \langle \tilde{x},\tilde{y}\rangle$, so we get $U_{x,y} = U_{\tilde{x},\tilde{y}}$ and $V_{x,y}=V_{\tilde{x},\tilde{y}}$. Therefore the sets $xU_{x,y}\times yV_{x,y}$ are either identical or disjoint, so they form a partition of $z^G\times (z^{-1})^G$. If $g\in G$, then $(xU_{x,y}\times yV_{x,y})^g = x^gU_{x^g,y^g}\times y^gV_{x^g,y^g}$, so conjugation by $g$ permutes these sets.\\

(2) The sum over $G$-conjugacy classes of parts has almost the desired divisibility.\\
As we explained above, by \autoref{IsaacsNavarroLemma}, \begin{align*}
\frac{1}{\chi(1)} \sum_{(\tilde{x},\tilde{y})\in xU_{x,y}\times yV_{x,y}} \chi(\tilde{x}\tilde{y}) = \frac{|U_{x,y}||V_{x,y}|}{\chi(1)|U_{x,y}V_{x,y}|}\chi(\widehat{xyU_{x,y}V_{x,y}}) \in \frac{|U_{x,y}|_p|V_{x,y}|_p}{\chi(1)_p}\mathcal{O}.
\end{align*} 
Also, since $x, y, U_{x,y}, V_{x,y}$ satisfy \eqref{UcontainsRcapNG}, the number of distinct $G$-conjugates of $xU_{x,y}\times yV_{x,y}$ is divisible by $$|G: \mathbf{N}_G(xU_{x,y}\times yV_{x,y})|_p \geq \frac{|R_{z,p}||G|_p}{|\mathbf{C}_G(z)|_p|U_{x,y}|_p|V_{x,y}|_p}.$$ Therefore, the sum over the union of $G$-conjugates of the part $xU_{x,y}\times yV_{x,y}$ is in $\frac{|R_{z,p}||G|_p}{\chi(1)_p|\mathbf{C}_G(z)|_p}\mathcal{O}$.\\

(3) The additional factor $p$.\\
The above argument shows divisibility without one factor of $p$. As explained after \eqref{UcontainsRcapNG}, if any of the following equalities does not hold, then the above estimate actually gives the missing factor $p$, proving the required divisibility in \autoref{conj_classsum}: for $N=\mathbf{N}_G(xU_{x,y}\times yV_{x,y})$, \begin{align*}
&|\langle x_p\rangle : \langle x_p\rangle\cap N| = |R_{x,p}: R_{x,p}\cap N|,\ |\langle y_p\rangle : \langle y_p\rangle\cap N| = |R_{y,p}: R_{y,p}\cap N|,\\& R_{x,p}\cap N=U_{x,y},\ \ R_{y,p}\cap N= V_{x,y},\\&|U_{x,y}|^2_p = |V_{x,y}|^2_p = |U_{x,y}|_p|V_{x,y}|_p\text{ so that }|U_{x,y}| = |V_{x,y}|,\\&x^{N} = xU_{x,y},\ y^{N}=yV_{x,y}.
\end{align*}
So suppose that all of these equalities hold. We show that $|U_{x,y}\cap V_{x,y}|$ is divisible by a sufficiently large power of $p$. Note that in the sum $\sum_{(\tilde{x},\tilde{y})\in xU_{x,y}\times yV_{x,y}}\chi(\tilde{x}\tilde{y})$, the number of pairs $(\tilde{x},\tilde{y})$ realizing the same product $\tilde{x}\tilde{y}$ is $|U_{x,y}\cap V_{x,y}|$. 

By the first equality, we get $\langle x_p\rangle = R_{x,p}\left(\langle x_p\rangle\cap N\right)$. Since $x_p^{-1}\notin R_{x,p}$, $R_{x,p}$ is a proper subgroup of the cyclic $p$-group $\langle x_p\rangle$, so this forces $$x_p\in N,\ R_{x,p}=U_{x,y},\ y_p\in N,\ R_{y,p}=V_{x,y}$$ where the second assertion follows from the second line of the equalities, and the last two assertions are proved analogously. 

By the final equality, for each $u\in U_{x,y}\leq \langle x_p\rangle$, we get $xu = x^g$ for some $g\in N$, hence $(xu)_p = x_pu = x_p^g$ and $u= x_p^{-1}x_p^g$. Therefore $$U_{x,y}\leq [x_p,N] \leq [N,N].$$ For each $g\in N$ we get $y^g = yv$ for some $v\in V_{x,y}\leq \langle y_p\rangle$, so $y_p^g = y_pv\in \langle y_p\rangle$ and $y_{p'}^g = y_{p'}$. Therefore $N$ normalizes $\langle y_p\rangle$ and centralizes $y_{p'}$. Since $\langle y_p\rangle$ has abelian automorphism group, we get $$U_{x,y} \leq [N,N]\leq \mathbf{C}_G(y).$$ 

Now we have all ingredients and are ready to prove the divisibility. Since $|U_{x,y}\cap \langle y_p\rangle| \leq |U_{x,y}| = |V_{x,y}|$, as subgroups of the cyclic $p$-group $\langle y_p\rangle$, we have $U_{x,y}\cap \langle y_p\rangle \leq V_{x,y}$. Therefore $U_{x,y}\cap V_{x,y} = U_{x,y}\cap \langle y_p\rangle$, so
\begin{align*}
|U_{x,y} : U_{x,y}\cap V_{x,y}| &= |U_{x,y}: U_{x,y}\cap \langle y_p\rangle| = |U_{x,y}\langle y_p\rangle:\langle y_p\rangle|\leq |\mathbf{C}_G(y):\langle y_p\rangle|_p =  \frac{|\mathbf{C}_G(z)|_p}{o(z_p)}.
\end{align*}
Therefore, $|U_{x,y}\cap V_{x,y}|$ is divisible by $\frac{|U_{x,y}|o(z_p)}{|\mathbf{C}_G(z)|_p}=\frac{|R_{z,p}|o(z_p)}{|\mathbf{C}_G(z)|_p}$. Finally, by the assumption $o(z_p)\chi(1)_p>|G|_p$ from the statement of \autoref{conj_classsum}, this number is divisible by $\frac{p|R_{z,p}||G|_p}{\chi(1)_p|\mathbf{C}_G(z)|_p}$. Therefore, if $W$ is the union of $G$-conjugates of $xU_{x,y}\times yV_{x,y}$, then 
$$\frac{1}{|U_{x,y}\cap V_{x,y}|} \sum_{(\tilde{x},\tilde{y})\in W}\tilde{x}\tilde{y}\in \mathbf{Z}(\mathbb{Z}G)$$ so that the sum over $W$ is
\begin{align*}
\sum_{(\tilde{x},\tilde{y})\in W}\frac{\chi(\tilde{x}\tilde{y})}{\chi(1)} = |U_{x,y}\cap V_{x,y}|\omega_\chi\left(\frac{1}{|U_{x,y}\cap V_{x,y}|} \sum_{(\tilde{x},\tilde{y})\in W}\tilde{x}\tilde{y}\right) \in \frac{p|R_{z,p}||G|_p}{\chi(1)_p|\mathbf{C}_G(z)|_p}\omega_\chi(\mathbf{Z}(\mathbb{Z}G)).
\end{align*}
Since $\omega_\chi(\mathbf{Z}(\mathbb{Z}G))\subseteq \mathcal{O}$, the sum satisfies the divisibility as claimed in \autoref{conj_classsum}.
\end{proof}

Note that in the proof, the assumption $o(z_p)\chi(1)_p\nmid |G|_p$ is used only to get the missing factor $p$. Therefore, the first two parts of the proof already show the following without this assumption.
\begin{crl}
Let $z\in G$. Then  \begin{equation}\omega_\chi(K_zK_{z^{-1}})\in \frac{|R_{z,p}||G|_p }{\chi(1)_p|\mathbf{C}_G(z)|_p}\mathcal{O}.
\end{equation}
\end{crl}

\section{Application: some consequences in character theory}
We record some applications of Wilde's conjecture. In this section, we study some immediate consequences in character theory. 

Rossi and Sambale \cite[Conjecture 5]{RS} conjectured that if $P$ is a Sylow $p$-subgroup of a finite group $G$ and $\chi\in\Irr(G)$, then $\chi|_P$ is an integral linear combination of characters induced from subgroups of $P$ of order $|P|/\chi(1)_p$. They mention that this conjecture would prove Wilde's conjecture for $p$-elements. In the other direction, Wilde's conjecture implies a weakening of this conjecture, using $\mathbb{Z}[1/p]$-linear combination instead of $\mathbb{Z}$.

\begin{prop}
Let $P$ be a Sylow $p$-subgroup of a finite group $G$ and $\chi\in\Irr(G)$. Then $\chi|_P = \sum c_i\psi_i^P$ where for each $i$, $c_i\in \mathbb{Z}[1/p]$ and $\psi_i\in \Irr(Q_i)$ for some $Q_i\leq P$ with $|P:Q_i|=\chi(1)_p$. 
\end{prop}

\begin{proof}
By Artin's theorem (cf. \cite[Theorem 5.21]{Isaacs}) we have $1_P = \sum_{C \text{ cyclic }\leq P}\frac{a_C}{|\mathbf{N}_P(C):C|}(1_C)^P$ for some $a_C\in \mathbb{Z}$. Hence $\chi|_P = \sum_{C\text{ cyclic }\leq P}\frac{a_C}{|\mathbf{N}_P(C):C|}(\chi|_C)^P$. For each cyclic $C\leq P$, we can take the unique subgroup $Q_C\leq C$ of order $\gcd(|C|, |G|/\chi(1))$, that is, the subgroup of $C$ consisting of all elements of order dividing $|G|/\chi(1)$. By \autoref{WildeConj}, $\chi|_C$ vanishes outside $Q_C$. Since $C$ is abelian, it follows that $\chi|_C = \frac{1}{|C:Q_C|}(\chi|_{Q_C})^C$, so that $$\chi|_P = \sum_{C\text{ cyclic }\leq P} \frac{a_C}{|\mathbf{N}_P(C):C||C:Q_C|}(\chi|_{Q_C})^P.$$ Finally, for each $C$, take any subgroup of $P$ containing $Q_C$ and having index $\chi(1)_p$ in $P$. Then $(\chi|_{Q_C})^P$ can be written as a $\mathbb{Z}_{\geq 0}$-combination of irreducible characters of this group induced to $P$.
\end{proof}

Harada's conjecture II \cite[Conjecture II]{Harada} asserts that for every finite group $G$, $\prod_{\chi\in\Irr(G)}\chi(1)$ divides $\prod_{K\in \cl(G)}|K|$, where $\cl(G)$ denotes the set of conjugacy classes of $G$. In other words, $$\left(\prod_{\chi\in\Irr(G)}\chi(1)\right)\left(\prod_{K\in \cl(G)}|\mathbf{C}_G(g_K)|\right)\text{ divides }|G|^{|\Irr(G)|}$$ where $g_K\in K$ for each $K$. The conjecture was verified for symmetric and alternating groups, general linear and unitary groups, and groups of small order \cite{Hida ,AA, Sugimoto}. However, the conjecture in its full generality is still wide open, even for soluble groups, to our knowledge. As an immediate consequence of Wilde's conjecture, we get a similar but much weaker statement:
\begin{prop}
Let $G$ be a finite group. Then $\left(\prod_{\chi\in\Irr(G)}\chi(1)\right)\left(\prod_{K\in \cl(G)}o(g_K)\right)$ divides $|G|^{|\cl(G)|}$, where $g_K\in K$ for each $K\in \cl(G)$.
\end{prop}

\begin{proof}
The character table of $G$ has nonzero determinant, so there is a bijection $\sigma: \Irr(G)\rightarrow \cl(G)$ such that $\chi(g_{\sigma(\chi)})\neq 0$ for every $\chi\in\Irr(G)$. By \autoref{WildeConj}, $\chi(1)o(g_{\sigma(\chi)})$ divides $|G|$.
\end{proof}

\begin{rmk}
In general, there is no bijection $\sigma: \Irr(G) \rightarrow  \cl(G)$ such that $\chi(1)_p$ divides $|\sigma(\chi)|_p$. For example, an extraspecial group $p^{1+4}$ has an irreducible character of degree $p^2$, while its conjugacy classes have size $1$ or $p$.
\end{rmk}

As another consequence, we get a partial result for a recent conjecture of Navarro and Tiep \cite[Conjecture A]{NT}. 
\begin{prop}\label{NavarroTiepConjPartial}
Let $G$ be a finite group, $H$ a cyclic subgroup, and $\theta\in \Irr(H)$. Let $$d = o(\theta)/\rad(o(\theta)),\ b = \prod_{\substack{q\text{ prime divisor of }|H|\\q\nmid o(\theta)}}(q-1)$$ where $\rad(o(\theta))$ denotes the product of all prime divisors of $o(\theta)$. Then for every prime $p$ there is an irreducible constituent $\chi$ of $\theta^G$ such that $\chi(1)$ divides $|G:H|d_{p'}\gcd(d_p, b)$.
\end{prop}
The original conjecture asserts that under the same assumption, $\chi(1)$ divides $|G:H|$ for some constituent $\chi$. Therefore, \autoref{NavarroTiepConjPartial} proves the conjecture for the cases where $d_{p'}\gcd(d_p,b)=1$ for some $p$. This includes when $o(\theta)$ is divisible by the square of at most one prime and has the same prime divisors as $|H|$, and when $o(\theta)$ is squarefree.

\begin{proof}
Let $g$ be a generator of $H$, and let $x=g^{|H|_pd_{p'}}$. Then $$o(x) = \frac{|H|_{p'}}{d_{p'}}\text{ and }o(\theta(x)) = \frac{o(\theta)}{ \gcd(o(\theta),|H|_p d_{p'})} = \rad(o(\theta)_{p'}).$$ So $\theta(x)$ is a primitive root of unity of squarefree order $\rad(o(\theta)_{p'})$, hence the primitive roots of unity of this order form a $\mathbb{Z}$-basis of the ring of integers of $\mathbb{Q}(\theta(x))$ (Hilbert's theorem 132).  In particular, no nonempty sum of distinct primitive roots of unity of this order is divisible by $p$ as an algebraic integer.

By the definition of induced character, $$\theta^G(x) =\frac{1}{|H|}\sum_{z\in G:x^z\in H}\theta(x^z) = \frac{1}{|H|}\sum_{z\in \mathbf{N}_G(\langle x\rangle)}\theta(x^z) = \frac{1}{|H|}\sum_{z\in \mathbf{N}_G(\langle x\rangle)}\theta^{z^{-1}}(x) $$ is a sum of some distinct primitive $\rad(o(\theta)_{p'})$th roots of unity, each appearing exactly $t:=|I_{\mathbf{N}_G(\langle x\rangle)}(\theta|_{\langle x\rangle})|/|H|$ times, where the group in the numerator is the inertia group. As noted above, $t_p$ is the largest power of $p$ that divides $\theta^G(x)$. Since it is a $\mathbb{Z}_{\geq 0}$-linear combination of $\chi(x)$ for $\chi\in \Irr(G)$, not all of them can be divisible by the power of $p$ larger than $t_p$. Therefore, there exists some irreducible constituent $\chi$ of $\theta^G$ such that $\chi(x)\neq 0$ and $pt_p$ does not divide $\chi(x)$. Since $\omega_\chi(x^G) = |x^G|\chi(x)/\chi(1)$ is an algebraic integer, we get $\chi(1)_p\leq |x^G|_pt_p$.

By \autoref{WildeConj} applied to all primes other than $p$, we get 
\begin{align*}
\chi(1)\mid &\frac{|G|_{p'}}{o(x)_{p'}}|x^G|_pt_p   = \frac{ |G|d_{p'}}{|H|}|I_{\mathbf{N}_G(\langle x\rangle)}(\theta|_{\langle x\rangle}):\mathbf{C}_G(x)|_p.
\end{align*} Note that $$I_{\mathbf{N}_G(\langle x\rangle)}(\theta|_{\langle x\rangle})/\mathbf{C}_G(x) \leq\{\sigma\in\Aut(\langle x\rangle) \mid \theta(x)=\theta(\sigma(x))\} \cong \{i \in (\mathbb{Z}/o(x)\mathbb{Z})^\times \mid i\equiv 1\text{ mod }o(\theta(x))\}.$$ Since $o(\theta(x))=\rad(o(\theta)_{p'})$, by the Chinese remainder theorem, the cardinality of right-hand side has $p$-part $b_p$. Therefore $\chi(1)$ divides $|G:H|d_{p'}b_p$. If $d_{p}\geq b_p$, then $\gcd(d_p,b)=b_p$ so we are done. If $d_p<b_p$, then by the same argument applied to a prime $\ell>|G|$ instead of $p$, we get another irreducible constituent $\psi$ of $\theta^G$ such that $\psi(1)$ divides $|G:H|d_{\ell'}b_{\ell} = |G:H|d = |G:H|d_{p'}d_p = |G:H|d_{p'}\gcd(d_p,b)$.
\end{proof}

\section{Application: divisibility of number of solutions of equations}

One of the common ways to use information about character ratios is via Frobenius' formula, which counts the number of ways to express a given element as a product of two elements chosen from two fixed conjugacy classes. Applying Wilde's conjecture to the original formula does not provide an impressive divisibility result, but formulas obtained by iterating Frobenius' formula benefit much more from Wilde's conjecture. We give another equivalent formulation of Wilde's conjecture in this direction, which is in fact the formulation we tried to exploit to attack the conjecture before adopting \autoref{conj_classsum}. Although it is equivalent to \autoref{WildeConj}, here we prove only one implication, since we wouldn't need the converse.
\begin{prop}\label{commutator_product_formulation}
Let $G$ be a finite group. Then for every $n\in \mathbb{Z}_{>0}$ and every $g\in G$, the following numbers are equal and divisible by $o(g)^{2n}$:
\begin{itemize}
\item The number of ways to pick elements $a_1, \dots, a_n, b_1,\dots, b_n, c$ from $G$ such that $$[a_1, b_1][a_2,b_2]\cdots [a_n, b_n] = [c,g].$$
\item The number of group homomorphisms $\varphi: \Pi_n\rightarrow G$ such that $\varphi(d)=g$, where $$\Pi_n=\langle a_1, \dots, a_n,b_1,\dots, b_n, c, d \mid [a_1,b_1]\cdots [a_n,b_n] = [c,d]\rangle.$$
\item The number of group homomorphisms $\varphi: \pi_1(\Sigma_{n+1})\rightarrow G$, where $\Sigma_{n+1}$ denotes a closed connected orientable surface of genus $n+1$, such that $\varphi(\ell)=g$ for a fixed standard generator $\ell$ of the fundamental group, that is, a loop that goes around one ``hole'' once.
\item The number (up to isomorphism) of (not necessarily connected) pointed principal $G$-covering spaces of $\Sigma_{n+1}$ whose monodromy along a fixed generator $\ell$ of the fundamental group of $\Sigma_{n+1}$ is $g$.
\end{itemize}
\end{prop}

\begin{proof}
It is a well-known consequence of a classical formula of Frobenius (see e.g. \cite[Section 2]{Gallagher}) that the number of ways to pick such elements of $G$, or such homomorphisms $\varphi: \Pi_n\rightarrow G$, is $$\sum_{\chi\in\Irr(G)}\left(\frac{|G|}{\chi(1)}\right)^{2n}|\chi(g)|^2.$$ Each summand is an algebraic integer divisible by $o(g)^{2n}$ by \autoref{WildeConj}. The last two interpretations follow from elementary algebraic topology.
\end{proof}

\begin{rmk}\label{Fundamental_group_remark}
One can easily find many variations of \autoref{commutator_product_formulation} with groups with presentation similar to the one for $\Pi_n$ and topological spaces having such a group as its fundamental group. For example, for a compact connected orientable surface of genus $n$ with $m$ boundary components, we get the fundamental group $$\langle a_1, \dots, a_n, b_1,\dots, b_n, c_1, \dots, c_m \mid [a_1,b_1]\cdots [a_n, b_n]c_1c_2\dots c_m = 1\rangle.$$ It admits a similar character-theoretic counting formula as above if we prescribe the images (precisely or up to conjugation) of $c_i$.
\end{rmk}

Of course, there is no need to stop at \autoref{commutator_product_formulation}. We have the following formulation which concerns a much more general counting problem; for instance, it covers the setting of \cite[Satz 1]{KW} and sometimes gives stronger divisibility for some primes.
\begin{prop}\label{gallagher_formulation}
Let $G$ be a finite group, $n, r\in \mathbb{Z}_{\geq 0}$ with $2n+r\geq 2$, and $g_1,\dots, g_s\in G$ be arbitrary elements with $s\in \mathbb{Z}_{>0}$. For each $i=1,\dots, r$, let $w_i$ be a word in $l_i\in \mathbb{Z}_{>0}$ variables $t_{i,1}, \dots, t_{i, l_i}$. The number $N$ of ways to choose elements $a_1,\dots, a_n, b_1,\dots,b_n, t_{1,1}, \dots, t_{r,l_r}, z_1,\dots, z_s\in G$ such that $$[a_1,b_1]\cdots [a_n,b_n]w_1(t_{1,1},\dots,t_{1,l_1})\cdots w_r(t_{r,1},\dots,t_{r,l_r})z_1\cdots z_s = 1\text{ and } z_i\in g_i^G\text{ for each }i=1,\dots,s$$ is divisible by $|G|\mu^{2n+r-2}\prod_{i=1}^{s}\frac{\mu}{\gcd(\mu,|\mathbf{C}_G(g_i)|)}$, where $\mu=\lcm(o(g_1),\dots,o(g_s))$.
\end{prop}

\begin{proof}
Again, by Frobenius' formula, orthogonality of characters, and convolution argument as in \cite[Section 2]{Gallagher}, we get the following formula for $N$:
\begin{equation}\label{word_character_formula}
N = |G|\sum_{\chi\in\Irr(G)} \left(\frac{|G|}{\chi(1)}\right)^{2n+r-2}\prod_{i=1}^{r}B_{i,\chi} \prod_{j=1}^{s}\omega_\chi(K_{g_j})
\end{equation}
where for each $i=1,\dots, r$ we set $B_{i,\chi} = \left(\frac{1}{|G|}\sum_{(t_{i,1},\dots, t_{i,l_i})\in G^{l_i}}\chi(w_i(t_{i,1},\dots,t_{i,l_i}))  \right)$. 

Let $\chi\in \Irr(G)$ be a character such that the corresponding summand in \eqref{word_character_formula} is nonzero. Then $\chi(g_j)\neq 0$ for all $j\in \{1,\dots, s\}$. By \autoref{WildeConj}, $\frac{|G|}{\chi(1)}$ is divisible by $o(g_j)$ for each $j$, hence $\mu$ divides $\frac{|G|}{\chi(1)}$. Since $\chi(g_j)$ is an algebraic integer and $\omega_\chi(K_{g_j}) = \frac{|G|}{\chi(1)} \frac{1}{|\mathbf{C}_G(g_j)|}\chi(g_j)$, we also see that $\mu/\gcd(\mu,|\mathbf{C}_G(g_j)|)$ divides $\omega_\chi(K_{g_j})$. Also, by \cite[Theorem B]{Isaacs-Systems}, each $B_{i,\chi}$ is an algebraic integer. Therefore every summand in \eqref{word_character_formula} is divisible by $|G|\mu^{2n+r-2}\prod_{i=1}^{s}\frac{\mu}{\gcd(\mu,|\mathbf{C}_G(g_i)|)}$.
\end{proof}

Although we used formulas based on Frobenius' formula to turn \autoref{commutator_product_formulation} and \autoref{gallagher_formulation} into a character-theoretic quantity in order to apply the original form of Wilde's conjecture, it is also natural to approach such divisibility problems by finding partitions, as in the proof of \autoref{conj_classsum}. In particular, Louis Solomon \cite{Solomon} studied divisibility of the number of solutions of systems of equations in finite groups using such approach. This was generalized in several papers, such as \cite{GRV, KM, BKV, BK}. It was also studied using character-theoretic methods, such as Isaacs \cite{Isaacs-Systems} and Kerber and Wagner \cite{KW}. We will both generalize and strengthen these results from both directions. 

Klyachko and Mkrtchyan \cite[Main Theorem]{KM} showed that in the notation of \autoref{BKV-extension} below, $|H|$ divides $|\Phi|$ if $q=0$. This $|\Phi|$ can be viewed as the number of solutions, satisfying various additional conditions, of equations in finite groups, see \cite[Section 3]{KM}. Brusyanskaya, Klyachko and Vasilev \cite[Main Theorem]{BKV} slightly generalized this to $q$ divisible by $|H|$. The following result combines their results with Isaacs' result \cite[Theorem B]{Isaacs-Systems}.

\begin{prop}\label{BKV-extension}
Let $G$ be a finite group, $H\leq G$ a subgroup, $F$ another (possibly infinite) group. Fix a number $q\in \mathbb{Z}_{\geq 0}$, a surjective homomorphism $\sigma: F\rightarrow \mathbb{Z}/q\mathbb{Z}$, where we set $\mathbb{Z}/0\mathbb{Z}=\mathbb{Z}$, and $t\in \sigma^{-1}(1+q\mathbb{Z})$. Let $F_0 = \ker\sigma$. If $\varphi \in \Hom(F,G)$, the \emph{$\varphi$-core} of $H$ is the subgroup $$H_\varphi=\mathbf{C}_G(\varphi(F_0))\cap \bigcap_{f\in F}H^{\varphi(f)}.$$ Suppose that $\Phi\subseteq \Hom(F,G)$ is a finite subset satisfying the following: \begin{enumerate}[label={\upshape(\roman*)}]
\item $\Phi$ is invariant under conjugation by $H$.
\item For each $\varphi\in \Phi$ and $h\in H_\varphi$, if $\psi\in \Hom(F,G)$ satisfies $\varphi|_{F_0} = \psi|_{F_0}$ and $\psi(t)=\varphi(t)h$, then $\psi\in\Phi$.
\end{enumerate}
Then for every choice of $s$ elements $f_1,\dots, f_s\in F$ and $s$ characters $\chi_1,\dots,\chi_s\in \Irr(G)$, the algebraic integer $\sum_{\varphi\in\Phi}\prod_{i=1}^{s}\chi_i(\varphi(f_i))$ is divisible by $\gcd(|H|, q)$, where we set $\gcd(|H|,0)=|H|$.
\end{prop}

\begin{proof}
Note that we can replace $H$ by any of its subgroups without altering $\sum_{\varphi\in\Phi}\prod_{i=1}^{s}\chi_i(\varphi(f_i))$. Since proving the divisibility for a subgroup of $H$ of order $\gcd(|H|,q)_p$ for each prime $p$ suffices, we may assume that $|H|$ is a prime power dividing $q$. The argument in \cite[Section 5]{BKV} is compatible with our character sum (instead of just $|\Phi|$) , so it suffices to prove the case $q=0$. 

By the proposition in \cite[Section 5]{KM} (see also \cite[Lemma 7]{Isaacs-Systems}), we get a partition of $\Phi$ where each part is the union of $|H:H_\varphi|$ pairwise disjoint $H$-conjugates of the subset $\{\varphi_h:h\in H_\varphi\}$, where $\varphi_h|_{F_0}=\varphi|_{F_0}$ and $\varphi_h(t)=\varphi(t)h$; such $\varphi_h$ always uniquely exists for each $h\in H_\varphi$ under our assumptions, so each part has exactly $|H|$ elements. Therefore it suffices to show that the average of $\prod_{i=1}^{s}\chi_i(\varphi(f_i))$ for these $|H|$ $\varphi$'s is an algebraic integer for each $\varphi\in \Phi$. The summand is invariant under conjugation by $H$, so we only need to show that $\frac{1}{|H_\varphi|}\sum_{\varphi_h:h\in H_\varphi}\prod_{i=1}^{s}\chi_i(\varphi_h(f_i))$ is an algebraic integer. We turn this sum into a form where \autoref{IsaacsNavarroLemma} can be applied. Note that if $f_i\in F_0$, then $\varphi_h(f_i)$ is independent of $h$, thus the quantity above becomes $$\frac{1}{|H_\varphi|}\left(\prod_{i: f_i\in F_0}\chi_i(\varphi(f_i))\right)\sum_{\varphi_h:h\in H_\varphi}\prod_{i:f_i\notin F_0}\chi_i(\varphi_h(f_i)).$$ In particular, if $f_i\in F_0$ for all $i$ then this number is immediately an algebraic integer, so we may assume that some $f_i$ is not in $F_0$.

Suppose $f_i\notin F_0$. We may write $f_i = u_it^{d_i}$ for some $u_i\in F_0$, where $d_i=\sigma(f_i)$. By replacing $\chi_i$ with $\overline{\chi_i}$ and $f_i$ with $f_i^{-1}$, we may assume $d_i>0$. Let $W_i=(G\wr C_{d_i})$, where $C_{d_i}$ is a cyclic group of order $|d_i|$. Let $\Delta_{i}$ be the diagonal embedding $G\rightarrow G^{d_i}\leq W_i$. For each wreath product $G\wr C_{d_i}$, take the irreducible character $\widetilde{\chi_i}\in \Irr(G\wr C_{d_i})$ that extends $\chi_i\boxtimes \chi_i\boxtimes \cdots \boxtimes \chi_i\in \Irr(G\times \cdots \times G)$ where each element of $C_{d_i}$ permutes the tensor factors. Then for a generator $\tau_i$ of $C_{d_i}$ and $h\in H_\varphi$, an elementary computation shows $$\widetilde{\chi_i}((\varphi(u_i)\varphi(t)h,\varphi(t)h,\dots,\varphi(t)h)\tau_i) =  \chi_i(\varphi(u_i)(\varphi(t)h)^{d_i}) = \chi_i(\varphi_h(f_i)).$$ 

Let $W = \prod_{i: d_i\neq 0}W_i$, $\Delta: G\rightarrow W, h \mapsto (\Delta_i(h))_{i: d_i\neq 0}$ and $\tilde{g} = \prod_{i:d_i\neq 0}\left((\varphi(u_i)\varphi(t), \varphi(t), \dots, \varphi(t))\tau_i\right)$. Then $\widetilde{\chi}=\boxtimes_{i: d_i\neq 0}\widetilde{\chi_i}$ is a character of $W$, and since $\varphi(u_i)\in \mathbf{C}_G(H_\varphi)$ and $\varphi(t) \in \mathbf{N}_G(H_\varphi)$, $$\sum_{\varphi_h:h\in H_\varphi}\prod_{i: d_i\neq 0}\chi_i(\varphi_h(f_i)) = \sum_{\varphi_h:h\in H_\varphi}\widetilde{\chi}(\tilde{g}\Delta(h)) = \widetilde{\chi}(\widehat{\tilde{g}\Delta(H_\varphi)}) = \widetilde{\chi}(\yhwidehat{\Delta(H_\varphi)\tilde{g}\Delta(H_\varphi)}).$$ By \autoref{IsaacsNavarroLemma} this is divisible by $|H_\varphi|$.
\end{proof}

The main advantage of this extension over the main theorems of \cite{KM, BKV} is that their results directly used the number of solutions of equations, while \autoref{BKV-extension} can be applied to \emph{smaller parts} of character-theoretic formulas that count the number of solutions. This is similar to the intended use of \cite[Theorem B]{Isaacs-Systems}. Indeed, if $\Phi$ is the set of homomorphisms which maps the generators $a_1,\dots, a_n$ of a rank $n$ free group to solutions of a system of equations considered in \cite{Isaacs-Systems}, then \autoref{BKV-extension} with $H=G$, $q=0$ and $\sigma$ any surjective homomorphism that maps the relevant words to $0$ tells us that $\frac{1}{|G|}\sum_{\varphi\in\Phi}\chi(\varphi(a_j)) = [\chi, \theta_j]$ is an algebraic integer for each $\chi\in\Irr(G)$, where $\theta_j(x)$ is the number of elements of $G^n$ which are solutions of the system and whose $j$th coordinate is $x$. This is precisely the conclusion of \cite[Theorem B]{Isaacs-Systems}.

The next result shows how to apply \autoref{BKV-extension} in the way \cite[Theorem B]{Isaacs-Systems} is applied, which enables us to use \autoref{WildeConj}. Recall that the character-theoretic formulas for counting number of solutions of equations usually involve convolutions of class functions that count the number of partial solutions, cf. \cite[Section 2]{Gallagher}.

\begin{prop}\label{BKV-Wilde}
Let $F, G, H, q$ and $\Phi\neq\emptyset$ be as in \autoref{BKV-extension}. For each $i=1,\dots, s$, let $f_i\in F$, $k_i\in \mathbb{Z}_{>0}$, $r_i\geq 0$ and $g_{i,1}, \dots, g_{i,r_i}\in G$. Also, let $\theta_i$ be a convolution of $k_i$ class functions of $G$ each of which is a linear combination of $\Irr(G)$ with algebraic integer coefficients. Suppose that $[\theta_i,\chi]=0$ whenever $\chi(g_{i,j})=0$ for some $j$. Let $\mu_i = \lcm\left( o(g_{i,1}),\dots, o(g_{i,r_i}),\gcd_{\varphi\in\Phi}o(\varphi(f_i))\right)$. Then $$ \frac{\sum_{\varphi\in\Phi}\prod_{i=1}^{s}\theta_i(\varphi(f_i))}{\gcd(|H|,q)\prod_{i=1}^{s}\mu_i^{k_i-1}}\text{ is an algebraic integer}.$$ 
\end{prop}

Here, the condition that $[\theta_i,\chi]=0$ when $\chi(g_{i,j})=0$ usually arises when we choose elements from prescribed conjugacy classes. For example, \eqref{word_character_formula} has the factors $\omega_\chi(K_{g_j})$.

\begin{proof}
By the orthogonality of irreducible characters, the convolution $\chi * \psi: g\mapsto \sum_{h\in G}\chi(gh^{-1})\psi(h)$ of $\chi,\psi\in\Irr(G)$ is $0$ if $\chi\neq \psi$ and $\frac{|G|}{\chi(1)}\chi$ if $\chi=\psi$. Hence each $\theta_i$ can be written as $$\theta_i = \sum_{\chi\in\Irr(G)} \left(\frac{|G|}{\chi(1)}\right)^{k_i-1}\beta_{i,\chi}\chi\text{ for some algebraic integer }\beta_{i,\chi}.$$  Therefore $$\sum_{\varphi\in\Phi}\prod_{i=1}^{s}\theta_i(\varphi(f_i)) = \sum_{\chi_1,\dots,\chi_s\in\Irr(G)}\left(\left(\prod_{i=1}^{s}\left(\frac{|G|}{\chi_i(1)}\right)^{k_i-1}\beta_{i,\chi_i}\right)\left(\sum_{\varphi\in\Phi}\prod_{i=1}^{s}\chi_i(\varphi(f_i))\right)\right).   $$
By assumption, $\beta_{i,\chi}=0$ whenever $\chi(g_{i,j})=0$ for some $j$, so the summand above for $\chi_1,\dots, \chi_s$ is nonzero only when $\chi_i(g_{i,j})\neq 0$ for all $i$ and $j$ and there exists at least one $\varphi\in \Phi$ such that $\chi_i(\varphi(f_i))\neq 0$ for all $i$. In that case, by \autoref{WildeConj}, $\left(\frac{|G|}{\chi_i(1)}\right)$ is divisible by $\mu_i$. Since $\beta_{i,\chi_i}$ are algebraic integers and $\sum_{\varphi\in\Phi}\prod_{i=1}^{s}\chi_i(\varphi(f_i))$ is an algebraic integer divisible by $\gcd(|H|,q)$ by \autoref{BKV-extension}, we get the desired divisibility.
\end{proof} 

\begin{exm}
Let $G$ be a finite group and $H$ a subgroup. Fix $g\in G$ and $n_1,\dots, n_k\in \mathbb{Z}_{>0}$. The number of solutions of $x_1^{n_1}\cdots x_k^{n_k}\in HgH$ is divisible by $|H|$ by applying ``Theorem on homomorphisms and double cosets'' in \cite{KM}, which is a consequence of their main theorem. \autoref{BKV-Wilde} shows that this number is divisible by $|H|\mu^{k-1}$, where $\mu = \gcd_{z\in HgH} o(z)$.
\end{exm}

\section{Application: Congruence of Hurwitz numbers}

In this section, we give an application in the direction of \autoref{Fundamental_group_remark}. Bryan and Pandharipande, in their study of the integrality part of the Gopakumar-Vafa conjecture (now proved by \cite{IP}), proposed a conjecture \cite[Conjecture 1.15, Remark 1.16]{BP} on the divisibility of certain Hurwitz numbers (see also \cite[Conjecture 4.7, Remark 4.8]{Bryan}). They consider certain curve $C_g$ of genus $g$ and denote by $D_{d,g},D_{d,g}^*,D_{d,g}^{**}$ and $D_{d,g}^{***}$ the weighted counts of its connected coverings of degree $d$ satisfying certain conditions (\cite[Theorem 4.5]{Bryan}), and by $\widetilde{D}_{d,g}, \widetilde{D}_{d,g}^{**}, \widetilde{D}_{d,g}^{***}$ the count without requiring the covering to be connected. Their conjecture asserts that $\Upsilon_{d,g} = (g-1)(27(g-1)D_{d,g}- 27D^*_{d,g} - D_{d,g}^{**})$ is divisible by $216$ whenever $d$ is not divisible by any of $4$, $6$ and $9$.

These numbers can be written entirely in group-theoretic terminology in the same manner as \autoref{commutator_product_formulation}, as given in the proof of \cite[Lemma 5.1]{Bryan}: in their notation, for $g$ the genus of the curve and $d$ the degree of coverings, $d!\widetilde{D}_{d,g}^{***}$ equals the number in \autoref{gallagher_formulation} with $G=S_d$ the symmetric group, $n=g$, $r=0$, $s=1$ and $g_1$ is an element of cycle type $(2^2,1^{d-4})$, that is, the product of two disjoint $2$-cycles. $d!\widetilde{D}_{d,g}^{**}$ has the same interpretation but setting $g_1$ to be a single $3$-cycle, and $d!\widetilde{D}_{d,g}$ is obtained by taking $s=2$ and $g_1, g_2$ to be transpositions. They also use another number denoted by $\widetilde{C}_{d,g}$ such that $d!\widetilde{C}_{d,g}$ has the same interpretation but with $g_1=1$. By convention they set $\widetilde{C}_{0,g}=1$, and $D_{0,g}=\widetilde{D}_{0,g} = \cdots = D_{0,g}^{***}=\widetilde{D}_{0,g}^{***}=0$. Then they use the following relations \cite[equations (2),\ (3)]{Bryan}, \cite[equation (2), corrected version]{BP} to study the connected versions: \begin{align}\label{Hurwitz_relation}&\widetilde{D}_{d,g}^{**} = \sum_{j=0}^{d} D_{j,g}^{**}\widetilde{C}_{d-j,g},\ \ \ \widetilde{D}_{d,g}^{***} = \sum_{j=0}^{d} D_{j,g}^{***}\widetilde{C}_{d-j,g},\nonumber\\&\widetilde{D}_{d,g} = \sum_{j=0}^{d}D_{j,g}\widetilde{C}_{d-j,g},\ \ \    D_{d,g} = D_{d,g}^* + 3D_{d,g}^{**} + 2D_{d,g}^{***}.
\end{align}
(The third relation does not appear in \cite{Bryan, BP}, but can be proved in the same way.)

\begin{prop}\label{Hurwitz}
Let $G$ be a finite group, $s\in \mathbb{Z}_{>0}$, $g_1,\dots, g_s\in G$, and $\mu = \lcm(o(g_1),\dots, o(g_s))$. For every connected orientable surface of genus $n\in \mathbb{Z}_{>0}$ with $s$ punctures, the number of pointed principal $G$-bundles whose monodromy at each puncture is $G$-conjugate to $g_1, \dots, g_s$, respectively, is divisible by $|G|\mu^{2n-2}\prod_{i=1}^{s}\frac{\mu}{\gcd(\mu, |\mathbf{C}_G(g_i)|)}$. When $G=S_d$, this is exactly the disconnected Hurwitz number for coverings of degree $d$, multiplied by $d!$. Moreover, if $n\geq 2$ and if $p\in \{2,3\}$ divides $\mu$, then this number is divisible by $|G|p^{2n-1}$.
\end{prop}
\begin{proof}
It is a well-known fact that this generalized version of Hurwitz number can be interpreted as the number in \autoref{gallagher_formulation}. The first divisibility claim is exactly \autoref{gallagher_formulation}. 

It remains to prove the final assertion. Let $p=2$ or $3$, and suppose that $p$ divides $\mu$ so that it divides $o(g_i)$ for some $i$. By \eqref{word_character_formula}, it suffices to show that $$p\text{ divides }\sum_{\chi\in\Irr(G)}\left( \frac{|G|}{p\chi(1)}\right)^{2n-2} \prod_{j=1}^{s}\omega_\chi(K_{g_j}).$$ Since $p$ divides some $o(g_i)$, by Brauer-Nesbitt the summands for characters of $p$-defect $0$ vanish. If $\chi$ has $p$-defect at least $2$, then $\left(|G|/p\chi(1)\right)^{2n-2}$ is divisible by $p$ and each $\omega_\chi(K_{g_j})$ is an algebraic integer, so we also get the required divisibility. 

The remaining part is the sum over characters of $p$-defect exactly one. By Brauer's theory of blocks of defect $1$ \cite[Theorem 3]{Brauer}, these characters are precisely the characters in the $p$-blocks of defect one. Let $B$ be a $p$-block of defect $1$ of $G$. By Dade's theory of blocks with cyclic defect groups \cite[Theorem 1]{Dade}, the number $k(B)$ of ordinary irreducible characters in $B$ is $e+(p-1)/e$ for some $e$ dividing $p-1$; since $p=2$ or $3$, we get $k(B)=p$. Since $p=2$ or $3$, $\left(|G|/p\chi(1)\right)^{2n-2}\equiv 1$ mod $p$ for each $\chi\in B$. Also, the reduction of $\omega_\chi$ modulo a maximal ideal $\mathfrak{p}$ containing $p$ in the ring of algebraic integers is the same for all $\chi\in B$. Therefore the sum over $B$ is $$\sum_{\chi\in B}\left( \frac{|G|}{p\chi(1)}\right)^{2n-2} \prod_{j=1}^s\omega_\chi(K_{g_j}) \equiv \sum_{\chi\in B}\prod_{j=1}^s\omega_\chi(K_{g_j}) \equiv k(B)\prod_{j=1}^{s}\omega_{\chi_1}(K_{g_j}) \equiv 0\text{ mod }\mathfrak{p}$$ where $\chi_1$ is any character in $B$. Now the sum over all blocks of $p$-defect $1$ is invariant under Galois group, so we get a rational integer in $\mathfrak{p}$, hence divisible by $p$.
\end{proof}

We now prove a strengthening of \cite[Conjecture 1.15]{BP}. To our knowledge, there was no published proof of \cite[Conjecture 1.15]{BP} in its full generality; Bryan \cite{Bryan} proved it for $d=2, 3$.

\begin{crl}\label{Hurwitz_Conj}
For all $d\geq 1$ and $n\geq 2$, we have $D_{d,n} \equiv D_{d,n}^{***} \equiv 0$ mod $2^{2n-1}$ and $D_{d,n}^{**}\equiv 0$ mod $3^{2n-1}$. Consequently, $\Upsilon_{d,n}$ is divisible by $432 = 2^4 3^3$.
\end{crl}

\begin{proof}
By \autoref{Hurwitz} applied to the description of $\widetilde{D}_{d,n}^{**}$, $\widetilde{D}_{d,n}^{***}$ and $\widetilde{C}_{d,g}$ from \cite{Bryan} we gave above, we get $\widetilde{D}_{d,n}^{***}\equiv \widetilde{D}_{d,n} \equiv 0$ mod $2^{2n-1}$, $\widetilde{D}_{d,n}^{**}\equiv 0$ mod $3^{2n-1}$, and $\widetilde{C}_{d,n}\in \mathbb{Z}$. Using $\widetilde{C}_{0,n}=1$, \eqref{Hurwitz_relation}, and induction, we get $D_{d,n}^{***}\equiv D_{d,n}\equiv 0$ mod $2^{2n-1}$ and $D_{d,n}^{**}\equiv 0$ mod $3^{2n-1}$. Now $$\Upsilon_{d,n} = (n-1)(27(n-1)D_{d,n}- 27D^*_{d,n} - D_{d,n}^{**})\equiv -(n-1)D_{d,n}^{**}\equiv 0\text{ mod }3^3$$ and \begin{align*}\Upsilon_{d,n}& = (n-1)(27(n-1)D_{d,n}- 27(D_{d,n} - 3D_{d,n}^{**} - 2D_{d,n}^{***}) - D_{d,n}^{**})\\&=  (n-1)(27(n-2)D_{d,n} +80D_{d,n}^{**} + 54D_{d,n}^{***})     \equiv 0\text{ mod }2^4.\qedhere\end{align*}
\end{proof}

\begin{rmk}
The proof of \autoref{Hurwitz_Conj} does not require Wilde's conjecture. For the last assertion of \autoref{Hurwitz}, we did not invoke \autoref{gallagher_formulation}, but only used \eqref{word_character_formula} which is independent of \autoref{WildeConj}. Nevertheless, \cite[Remark 1.16]{BP} suggests that additional divisibility results such as \autoref{Hurwitz} might be useful in the theory of Hurwitz numbers and related concepts.
\end{rmk}

\end{document}